\documentclass[12pt]{article}
\usepackage{amsmath,amsthm,amssymb,latexsym}
\usepackage{enumerate}
\usepackage[hidelinks]{hyperref}
\usepackage[T1]{fontenc}
\usepackage{fullpage}
\usepackage{cleveref}

\newcommand{\Z}{\mathbb Z}
\DeclareMathOperator*{\lcm}{lcm}

\theoremstyle{plain}
\newtheorem{theorem}{Theorem}[section]
\newtheorem{lemma}{Lemma}[section]
\newtheorem{proposition}{Proposition}[section]
\newtheorem{corollary}{Corollary}[section]
\newtheorem{conj}{Conjecture}[section]

\theoremstyle{definition}

\theoremstyle{remark}
\newtheorem*{remark}{Remark}

\providecommand{\keywords}[1]{%
  \par\noindent
  {\small\textbf{\textit{Keywords---}} #1\par}%
}

\begin{document}

\title{On the Least Prime Factor of a Binomial Coefficient}
\author{Samin Riasat}

\maketitle


\begin{abstract}
Let $p(n,k)$ be the least prime factor of $\binom nk$. We study the conjecture that $p(n,k)\le n/k$ for $n>k^2$, with the known exception $(62,6)$. Using the classical quotient-divisibility obstruction and a uniform bound on the divisor counts of binomial coefficients, we reduce the search at fixed $k$ to at most $\exp(((\log 2)^2+o(1))k/\log k)$ candidates. We also show that the number of counterexample pairs with $n\le X$ is $O(X\exp(-c\sqrt{\log X}\log\log X))$ for some absolute $c>0$. In particular, for almost all $n$, the inequality holds for every $k$ with $k^2<n$. Complementary-divisor congruences improve the cutoff to $n=O(2^k/\sqrt{k})$ when $k+2$ is prime. When $k+1$ is prime, they show that every counterexample beyond a cutoff of the same order lies in the family $n=k\binom{k-1}{r}+r$, where $r=n\bmod k$. For counterexamples in this family, put $\rho=\min(r,k-1-r)$ and $L=\lcm(1,\ldots,\rho+2)$. We prove that $k+2$ divides one of the two integers
\[
 L\,\rho(\rho+2)(\rho+1)^2,\qquad
 L\,(\rho+1)(\rho+2)^2(\rho+3).
\]
This yields a finite reduction at fixed $\rho$ and the restriction $\rho\ge(1-o(1))\log k$. Computationally, we verify the conjecture for all $k\le300$ by a meet-in-the-middle search over the quotient-divisibility candidates, and we exclude further counterexamples in this family for $\rho\le70$. Consequently, when $k+1$ is prime, every further counterexample beyond the cutoff has $k\ge301$, $r$ even and $\rho\ge71$. We also discuss the dependence of the least prime factor on the relative growth of $n$ and $k$.
\end{abstract}


\section{Introduction}

Let $n>k$ be positive integers, and let $p(n,k)$ denote the least prime factor of the binomial coefficient $\binom nk$. We consider the following conjecture, attributed to Selfridge; see Erd\H{o}s \cite{E} and Erd\H{o}s--Lacampagne--Selfridge \cite{ELS88,ELS93}.

\begin{conj}\label{conj}
If $n>k^2$, then
\[
 p(n,k)\le \frac nk,
\]
with the unique exception $(n,k)=(62,6)$.
\end{conj}

The case $k=1$ is immediate, and henceforth we assume $k\ge2$. Throughout, a counterexample to the inequality means a pair satisfying $n>k^2$ and $p(n,k)>n/k$, including the known exception $(62,6)$. See also the broader conjectural bounds in \cite{ELS88,ELS93}.
The conjecture is closely related to the theory of \emph{good} binomial coefficients, namely those whose prime factors are all greater than $k$.
Every counterexample in our terminology corresponds to a good binomial coefficient, since $p(n,k)>n/k>k$. We write $v_\ell(x)$ for the $\ell$-adic valuation of a positive integer $x$, and $[x]_m$ for the least nonnegative residue of an integer $x$ modulo $m$. The functions $\omega$ and $\Omega$ count prime factors without and with multiplicity, respectively. A positive integer is called $k$-smooth if all its prime divisors are at most $k$.
We write $\ell^a\parallel x$ when $v_\ell(x)=a$.
We denote the prime-counting function by $\pi(x)$
and the divisor-counting function by $\tau(x)$.
All logarithms are natural unless a base is specified.

For fixed $k$, the least prime factor $p(n,k)$ is unbounded as $n$ varies, and the conjectured bound $n/k$ is sharp under Schinzel's hypothesis H. By contrast, Konyagin's theorem implies that, for every fixed $A>1$ and sufficiently large $k$, one has $p(n,k)\le k$ whenever $2k\le n\le k^A$. We discuss these results in \autoref{sec:growth}.

We give a self-contained derivation of the classical quotient-divisibility obstruction, use it to construct an explicit finite search space for each $k$, and combine this with a divisibility characterization for $p(n,k)>k$. In \autoref{sec:analytical} and \autoref{sec:complement}, we derive a prime-factor bound, a subexponential candidate-count bound, a quantitative bound for the total number of counterexamples with $n\le X$, and complementary-divisor congruences. The latter lead to improved upper cutoffs governed by the arithmetic of $k+1$ and $k+2$, and to a finite reduction at fixed distance of $r$ from the ends of the residue interval.

In \autoref{sec:computation}, we verify \autoref{conj} for $k\le300$ by a meet-in-the-middle search, extending the previously reported ranges $k\le101$ \cite{ELS93} and $k\le200$ \cite{J}. For $n=qk+r$, $0\le r<k$, we also exclude further counterexamples satisfying
\[
 q=\binom{k-1}{r},\qquad \min(r,k-1-r)\le70.
\]
When $k+1$ is prime, every further counterexample beyond the cutoff in \autoref{cor:complement} satisfies $q=\binom{k-1}{r}$, and hence $k\ge301$ and $\min(r,k-1-r)\ge71$ by \autoref{cor:h1bound}.

\section{Sharpness and growth regimes}\label{sec:growth}

\subsection{Unboundedness and conditional sharpness}

For fixed $k\ge2$, the function $p(n,k)$ is unbounded as $n$ varies. Indeed, given $y\ge2$, choose for every prime $\ell\le y$ a positive integer $a_\ell$ such that $\ell^{a_\ell}>k$, and put $M=\prod_{\ell\le y}\ell^{a_\ell}$. If $n=tM-1>k^2$, the lowest $a_\ell$ base-$\ell$ digits of $n$ are all $\ell-1$. Lucas's theorem gives $\ell\nmid\binom nk$ for every such $\ell$, so $p(n,k)>y$.

The conditional sharpness of $n/k$ is a classical consideration (see \cite{E,ELS93}). For completeness, let $L=\lcm(1,\ldots,k)$. The linear polynomials
\[
 f_i(t)=\frac{L}{i}t+1,\qquad 1\le i\le k,
\]
are irreducible and have no fixed prime divisor of their product, since $f_i(0)=1$ for all $i$. Schinzel's hypothesis H therefore predicts infinitely many positive integers $t$ for which every $f_i(t)$ is prime. For $n=Lt+k$,
\[
 \binom nk=\prod_{i=1}^k f_i(t).
\]
For these values of $t$, the smallest factor is $f_k(t)=n/k$.
Thus, conditionally on hypothesis H, the constant $1$ in the conjectured bound $n/k$ is optimal, even when $k$ is fixed.

\subsection{Polynomial growth and extremal functions}
Let $g(k)$ be the least integer $n>k+1$ for which $\binom nk$ is good. Konyagin \cite{K} proved that $\log g(k)\gg(\log k)^2$. Erd\H{o}s--Lacampagne--Selfridge \cite{ELS93} established an exponential upper bound on $n$ for good coefficients of positive deficiency. Digit-based computation of $g(k)$ has also been developed extensively; see \cite{SSW}.

For real $y\ge2$ and fixed $A>1$, define
\begin{align*}
 G(k,y)&=\min\{n\in\Z:n\ge2k,\ p(n,k)>y\},\\
 F_A(k)&=\max\{p(n,k):n\in\Z,\ 2k\le n\le k^A\},
\end{align*}
where $F_A(k)$ is defined when the interval is nonempty. For all sufficiently large $k$, Konyagin's bound gives $g(k)>2k$ and hence $G(k,k)=g(k)$. Directly from the definitions,
\begin{equation}\label{eq:extremal-equivalence}
 F_A(k)\le y\quad\Longleftrightarrow\quad G(k,y)>k^A.
\end{equation}
In particular, for every fixed $A>1$, Konyagin's theorem implies $F_A(k)\le k$ for all sufficiently large $k$: indeed $\log(k^A)=A\log k=o((\log k)^2)$. When $A>2$, this upper bound improves on $n/k$ in the range $k^2<n\le k^A$. Determining the asymptotic size of $F_A(k)$, or the growth of $G(k,y)$ away from the diagonal $y=k$, is a distinct extremal problem; we return to it in the final section.

\section{Preliminary results and divisibility criteria}\label{sec:prelim}

\begin{proposition}\label{prop:elementary}
Assume $n>k^2$. Then $p(n,k)\le n/k$ in each of the following cases.
\begin{enumerate}[(a)]
\item $k\mid n$;
\item $n/\gcd(n,k)$ is composite;
\item $\Omega(n)>\Omega(k)$.
\end{enumerate}
\end{proposition}
\begin{proof}
Let $d=\gcd(n,k)$. The identity
\begin{equation}\label{eq:id}
 k\binom nk=n\binom{n-1}{k-1}
\end{equation}
shows that $n/d\mid\binom nk$. If $k\mid n$, this immediately gives (a). If $n/d$ is composite, then $p(n,k)\le\sqrt{n/d}<n/k$, proving (b). A counterexample therefore has $n/d$ prime and $d<k$, so $\Omega(n)=\Omega(d)+1\le\Omega(k)$. This proves (c) by contraposition.
\end{proof}

\begin{theorem}\label{main}
\begin{enumerate}[(a)]
\item \label{main-1} If $1\le r\le n-k$ and $\binom{k+r}{r}\nmid\binom{n-k}{r}$, then $p(n,k)\le k+r$.
\item \label{main-2} If $p(n,k)>k$, there exists a least integer $1\le r\le n-k$ for which $\binom{k+r}{r}\nmid\binom{n-k}{r}$, and it satisfies $p(n,k)=k+r$.
\end{enumerate}
\end{theorem}

We use the following classical result.

\begin{lemma}[Kummer's theorem]\label{lem:kummer}
Let $q$ be prime. Then $v_q\bigl(\binom nk\bigr)$ is the number of carries in adding $k$ and $n-k$ in base $q$.
\end{lemma}

\begin{lemma}\label{lem:largeprime}
Let $q$ be a prime with $k<q\le n$. Then
\begin{enumerate}[(a)]
\item \label{kummer-1} $q\mid\binom nk$ if and only if $[n]_q<k$;
\item \label{kummer-2} $q\mid\binom{n-k}{q-k}$ if and only if $[n]_q\ge k$.
\end{enumerate}
\end{lemma}

\begin{proof}
In each case the lower argument is less than $q$.
Consequently, a carry occurs in the corresponding
base-$q$ addition if and only if a carry occurs
at the units digit.

For \eqref{kummer-1}, this occurs precisely when
$[n-k]_q+k\ge q$, equivalently $[n]_q<k$.
For \eqref{kummer-2}, it occurs precisely when
$[n-q]_q+q-k\ge q$, equivalently $[n]_q\ge k$.
The assertions follow from \autoref{lem:kummer}.
\end{proof}

\begin{proof}[Proof of \autoref{main}]
For \eqref{main-1}, the identity
\[
 \binom{n}{k+r}\binom{k+r}{r}=\binom nk\binom{n-k}{r}
\]
shows that failure of the divisibility forces a common prime factor of $\binom{k+r}{r}$ and $\binom nk$. Hence $p(n,k)\le k+r$.

For \eqref{main-2}, write $p(n,k)=k+r'>k$. By \autoref{lem:largeprime}, $k+r'$ does not divide $\binom{n-k}{r'}$, but it divides $\binom{k+r'}{r'}$. Thus a first failure $r\le r'\le n-k$ exists, and (a) gives $k+r'\le k+r$. Therefore $r=r'$.
\end{proof}

\begin{corollary}[Divisibility-chain obstruction]\label{cor:chain}
Suppose $n>k^2$ and $p(n,k)>n/k$. Put $R=\lfloor n/k\rfloor-k$. Then
\[
 \binom{k+i}{i}\mid\binom{n-k}{i}
 \qquad(1\le i\le R).
\]
\end{corollary}
\begin{proof}
By \autoref{main}\eqref{main-2}, the first failure occurs at $p(n,k)-k>n/k-k\ge R$.
\end{proof}

\begin{theorem}[Structure of a counterexample]\label{thm:structure}
Suppose $n>k^2$ and $p(n,k)>n/k$. Let $d=\gcd(n,k)$.
Then $n=dp$ and $k=dm$, where $p$ is prime, $m\ge2$, and $p>dm^2$.

If in addition $n\ge k(k+1)$, then $k+1\mid n+1$.
Writing $n+1=t(k+1)$, there is a positive integer $s$ such that
\[
 t=1+ds
 \quad\text{and}\quad
 p=m+s(k+1).
\]

\end{theorem}

\begin{proof}
By \autoref{prop:elementary}, $n/d$ is prime and $d<k$.
Hence $n=dp$ and $k=dm$, where $p$ is prime and $m\ge2$.
The inequality $n>k^2$ gives $p>dm^2$.

If $n\ge k(k+1)$, then \autoref{cor:chain} at $i=1$
gives $k+1\mid n-k$, equivalently $k+1\mid n+1$.
Substituting $n=dp$ and $k=dm$ into $n+1=t(k+1)$ gives
$d(p-tm)=t-1$. Now take $s=p-tm$.
\end{proof}

\begin{proposition}[Integral-orbit criterion]\label{prop:orbit}
Assume $n+1=t(k+1)$ and define
\[
 M_i=\frac{\binom{n-k}{i}}{\binom{k+i}{i}}
 \qquad(0\le i\le n-k),
\]
so that $M_0=1$. For $1\le i\le n-k$,
\[
 M_i=M_{i-1}\frac{(t-1)(k+1)-i+1}{k+i}.
\]
If $M_{i-1}$ is an integer, then
\[
 M_i\in\Z
 \quad\Longleftrightarrow\quad
 \frac{k+i}{\gcd(k+i,t(i-1))}\mid M_{i-1}.
\]
\end{proposition}
\begin{proof}
The recurrence follows by taking the ratio of successive binomial quotients and substituting $n-k=(t-1)(k+1)$. The numerator and denominator in the recurrence have greatest common divisor
\[
 \gcd(n+1,k+i)=\gcd(t(k+1),k+i)=\gcd(t(i-1),k+i).
\]
After cancellation, integrality of $M_i$ is equivalent to divisibility of $M_{i-1}$ by the reduced denominator.
\end{proof}

\begin{corollary}\label{cor:smalli}
Under the hypotheses of \autoref{thm:structure} with $R=\lfloor n/k\rfloor-k\ge2$, let $t=(n+1)/(k+1)$. Then
\[
 k+2\mid t(t-1).
\]
If $R\ge3$, then
\[
 k+3\mid 2t(t-1)(2t-1).
\]
\end{corollary}

\begin{proof}
Since $M_1=t-1$, the criterion at $i=2$ gives $k+2\mid t(t-1)$. For $i=3$, reduction modulo $k+3$ gives $M_2\equiv(t-1)(2t-1)$, since $k+2\equiv-1$ and $k+1\equiv-2$. The criterion at $i=3$ now yields the second divisibility.
\end{proof}

\section{A quotient-divisibility obstruction}

The following obstruction follows from \cite[Lemma~2]{ELS93}; we give a direct Kummer proof.

\begin{theorem}[Quotient-divisibility lemma]\label{thm:quotient}
Let $n=qk+r>k^2$, where $0\le r<k$.
If $p(n,k)>n/k$, then
\begin{equation}\label{eq:qdivides}
 q\mid\binom{k-1}{r}.
\end{equation}
In particular, $2\le r\le k-3$, and
\begin{equation}\label{eq:explicitcutoff}
 n\le k\binom{k-1}{r}+r
 \le k\binom{k-1}{\lfloor(k-1)/2\rfloor}+k-3.
\end{equation}
\end{theorem}

\begin{proof}
Let $\ell^a\parallel q$, and set $b=v_\ell(k)$. Since $\ell\le q<p(n,k)$, Kummer's theorem implies that there are no carries in the base-$\ell$ addition $(n-k)+k=n$. Equivalently, for every $j\ge1$,
\[
 [n]_{\ell^j}\ge[k]_{\ell^j}.
\]
For $1\le j\le a+b$, we have $\ell^j\mid qk$, hence $[n]_{\ell^j}=[r]_{\ell^j}$. For $b<j\le a+b$, the residue $[k]_{\ell^j}$ is nonzero and therefore
\[
 [r]_{\ell^j}\ge[k]_{\ell^j}>[k-1]_{\ell^j}.
\]
The residue criterion gives at least $a$ borrows in the base-$\ell$ subtraction $(k-1)-r$, hence
\[
 v_\ell\left(\binom{k-1}{r}\right)\ge a.
\]
As this holds for every $\ell^a\parallel q$, it proves \eqref{eq:qdivides}. Since $q\ge k$, the divisibility excludes $r\in\{0,1,k-2,k-1\}$, for which the binomial coefficient is at most $k-1$. Thus $2\le r\le k-3$. The upper bounds follow from $q\le\binom{k-1}{r}$ and the maximality of the central binomial coefficient.
\end{proof}

For each fixed $k$, the candidate set is
\[
 \mathcal C_k=\{qk+r:1\le r<k,\ q\ge k,\ q\mid\binom{k-1}{r}\}.
\]
By \autoref{thm:structure}, every counterexample in $\mathcal C_k$ satisfies
\begin{equation}\label{eq:candidatefilters}
 \frac{qk+r}{\gcd(k,r)}\quad\text{prime},
\end{equation}
and, if $q>k$, reducing $k+1\mid n+1$ modulo $k+1$ gives
\begin{equation}\label{eq:qmod}
 q\equiv r+1\pmod{k+1}.
\end{equation}

\begin{corollary}[Truncated digit obstruction]\label{thm:digit}
Let $n=qk+r>k^2$, where $0\le r<k$.
If $p(n,k)>n/k$, then for every prime power
$\ell^a\parallel q$,
putting $b=v_\ell(k)$, one has
\begin{equation}\label{eq:digit}
 [r]_{\ell^j}\ge[k]_{\ell^j}\qquad (1\le j\le a+b).
\end{equation}
In particular, $\ell^{a+b}<k$. For $k^2<n<k(k+1)$ with squarefree $k$,
\eqref{eq:digit} takes the form
\begin{equation}\label{eq:squarefree}
 [n-k^2]_{\ell^2}\ge[k]_{\ell^2}\qquad\text{for each prime }\ell\mid k.
\end{equation}
\end{corollary}

\begin{proof}
The inequalities \eqref{eq:digit} follow from the proof of \autoref{thm:quotient}. If $\ell^{a+b}>k$, then $r\ge k$; equality $\ell^{a+b}=k$ contradicts $v_\ell(k)=b$. The squarefree case follows by taking $a=b=1$.
\end{proof}

\begin{remark}
The prime-power restriction $\ell^{a+b}<k$ also follows from \autoref{thm:quotient} by counting the possible Kummer carries. The full inequalities \eqref{eq:digit} are stronger than quotient divisibility.
For example, $k=30$, $r=10$, $q=30$ satisfies
$q\mid\binom{k-1}{r}$ but fails $[r]_9\ge[k]_9$ (since $1<3$).
Thus the digit conditions give an additional filter.
\end{remark}

\begin{corollary}[The short strip]\label{thm:short}
Suppose $k^2<n<k(k+1)$ and $p(n,k)>n/k$. For every exact prime-power divisor $\ell^a\parallel k$ one has
\[
 \ell^{2a}<k.
\]
In particular $k$ has at least three distinct prime divisors.
\end{corollary}

\begin{proof}
Apply \autoref{thm:digit} with $q=k$. Multiplying the inequalities $\ell^{2a}<k$ over $\ell\mid k$ gives $k^2<k^{\omega(k)}$.
\end{proof}

\begin{remark}
For a good coefficient, \cite[Lemma~2]{ELS93} gives $a_{k-j}\mid k\binom{k-1}{j}$, where $a_{k-j}$ is the $k$-smooth part of $n-j$. In a counterexample, $n-r=qk$ is $k$-smooth: otherwise a prime divisor $>k$ of this term divides $q$ and survives division by $k!$. Hence $a_{k-r}=qk$, proving \eqref{eq:qdivides} directly from the classical lemma. The general exponential cutoff also follows from the positive-deficiency bound of \cite[Theorem~3]{ELS93}.
\end{remark}

\section{Analytical bounds and the size of the candidate set}\label{sec:analytical}

For a fixed $k$ and an integer $q\ge2$, put
\[
 K_q=\prod_{\ell\mid q}\ell^{v_\ell(k)},
\]
where the product is over primes $\ell$ dividing $q$. Thus $K_q$ is the largest divisor of $k$ supported on primes dividing $q$.

\begin{theorem}[Prime-factor bound]\label{thm:omega}
Let $n=qk+r>k^2$, where $0\le r<k$. If $p(n,k)>n/k$, then
\begin{equation}\label{eq:omegabound}
 qK_q<k^{\omega(q)}.
\end{equation}

Consequently, the inequality
$p(n,k)\le n/k$ holds whenever
$n\ge k^{t+1}$ and $\omega(q)\le t$ for
some positive integer $t$.
In particular, it holds whenever $q$ is a prime power.
\end{theorem}
\begin{proof}
For each $\ell^a\parallel q$, \autoref{thm:digit} gives $\ell^{a+v_\ell(k)}<k$. Multiplying over all primes dividing $q$ yields \eqref{eq:omegabound}. If $n\ge k^{t+1}$, then $q\ge k^t$, contradicting \eqref{eq:omegabound} when $\omega(q)\le t$. Finally, $q\ge k$ excludes the case $\omega(q)=1$.
\end{proof}

In particular, if $q\ge \exp(\alpha k)$ for a fixed $\alpha>0$, a counterexample requires $\omega(q)>\alpha k/\log k$.

\begin{proposition}[Residue restriction]\label{prop:endpoints}

Suppose $n=qk+r>k^2$, where $0\le r<k$, and
$p(n,k)>n/k$. For every prime $\ell\mid\gcd(q,k)$
with $\ell^b\parallel k$, one has
\[
 \ell^b\le r\le k-1-\ell^b.
\]
\end{proposition}
\begin{proof}
The lowest $b$ base-$\ell$ digits of $k-1$ are all $\ell-1$. If $r<\ell^b$, the base-$\ell$ digits of $r$ are bounded by the corresponding digits of $k-1$, so Lucas's theorem gives $\ell\nmid\binom{k-1}{r}$, contradicting \eqref{eq:qdivides}. Apply symmetry of the binomial coefficient for the other inequality.
\end{proof}

\begin{corollary}\label{cor:rho-log}
For every counterexample with sufficiently large $k$,
writing $n=qk+r$ with $0\le r<k$, one has
\[
 \min(r,k-1-r)\gg\log k,
 \qquad \omega(q)\gg\log k.
\]
\end{corollary}
\begin{proof}
Put $\rho=\min(r,k-1-r)$. Since $\binom nk$ is good, Konyagin's bound gives $\log n\gg(\log k)^2$. On the other hand, $q\le\binom{k-1}{\rho}\le k^\rho$ and $n<k(q+1)\le2kq$. Thus $\log n\le(\rho+1)\log k+\log 2$, proving the first assertion. Since $qK_q<k^{\omega(q)}$ and $K_q\ge1$, the same lower bound for $\log n$ gives $\omega(q)\gg\log k$.
\end{proof}

\begin{theorem}[Candidate-count bound]\label{thm:count}
For each fixed $k\ge2$, let $\mathcal S_k$ consist of the integers in $\mathcal C_k$ satisfying \eqref{eq:qmod} whenever $q>k$. Then
\begin{equation}\label{eq:count}
 \begin{split}
 |\mathcal S_k|\le |\mathcal C_k|
 &\le\sum_{r=1}^{k-1}\tau\left(\binom{k-1}{r}\right)\\
 &\le\exp\left(\bigl((\log 2)^2+o(1)\bigr)\frac{k}{\log k}\right),
 \end{split}
\end{equation}
as $k\to\infty$.
\end{theorem}
\begin{proof}
Put $B=\binom{k-1}{r}$ and $z=k/(\log k)^2$. By Kummer's theorem, $v_\ell(B)\le\lfloor\log_\ell(k-1)\rfloor$ for each prime $\ell$. For sufficiently large $k$, we have $z>\sqrt{k}$, so $v_\ell(B)\le1$ for $\ell>z$.

The contribution of primes at most $z$ to $\log\tau(B)$ is bounded by
\[
 \pi(z)\log(1+\log_2 k)=o(k/\log k),
\]
by the prime number theorem. Each prime $\ell>z$ dividing $B$ contributes $\log 2$ to $\log\tau(B)$ and at least $\log z$ to $\log B$. Consequently, uniformly in $r$,
\[
 \log\tau(B)\le o(k/\log k)+\frac{\log 2}{\log z}\log B.
\]
Using $\log B\le(k-1)\log 2$ and $\log z\sim\log k$, we obtain
\[
 \tau(B)\le\exp\left(\bigl((\log 2)^2+o(1)\bigr)\frac{k}{\log k}\right).
\]
Summation over at most $k-1$ residues contributes only $O(\log k)$ to the logarithm of the upper bound, which proves \eqref{eq:count}.
\end{proof}

\begin{theorem}[Exceptional-set bound]\label{thm:exceptional}
For $X\ge 2$, put
\[
 E(X)=\#\{(n,k)\in\Z_{>0}^2:k^2<n\le X,\ p(n,k)>n/k\}.
\]
There exists an absolute constant $c>0$ such that, as $X\to\infty$,
\begin{equation}\label{eq:exceptional}
 E(X)\ll X\exp\bigl(-c\sqrt{\log X}\log\log X\bigr).
\end{equation}
In particular, for almost all $n$, the inequality $p(n,k)\le n/k$ holds for every $k$ with $k^2<n$.
\end{theorem}
\begin{proof}
By Konyagin's bound \cite{K}, every counterexample with $n\le X$ has $k\le Y:=\exp(C\sqrt{\log X})$ for some absolute constant $C>0$. Writing $n=qk+r$, $0\le r<k$, we have $q\mid\binom{k-1}{r}$ by \autoref{thm:quotient}, so $n-r=qk$ is $Y$-smooth. Let $\Psi(X,Y)$ count the positive $Y$-smooth integers up to $X$. Each counterexample is determined by $(n-r,k,r)$; hence $E(X)\le Y^2\Psi(X,Y)$.

By Rankin's method, for $0<\delta<1/2$,
\[
 \Psi(X,Y)\le X^{1-\delta}
 \prod_{\ell\le Y}(1-\ell^{-1+\delta})^{-1},
\]
where the product is over primes. Taking $\delta=(\log\log X)/(4\log Y)$ and using Mertens' estimate, we obtain
\[
 \log\prod_{\ell\le Y}(1-\ell^{-1+\delta})^{-1}
 \ll Y^\delta\log\log Y
 \ll (\log X)^{1/4}\log\log X.
\]
Consequently,
\[
 \log\frac{E(X)}X
 \le -\left(\frac1{4C}+o(1)\right)
 \sqrt{\log X}\log\log X,
\]
where the contribution $2\log Y$ has been absorbed into the $o(1)$ term. This proves \eqref{eq:exceptional}.
\end{proof}

For every positive integer $j$, put $L_j=\lcm(1,\ldots,j)$, and define $D_k=L_k/k$. Farhi's identity \cite{Farhi} states that
\begin{equation}\label{eq:farhi}
 \lcm_{0\le r<k}\binom{k-1}{r}=D_k.
\end{equation}
It follows that every counterexample satisfies $qk=n-r\mid L_k$. The reduction $kq\mid L_k$ also appears in the online report \cite{J}, which reports an exhaustive search for $k\le200$.

\begin{remark}[Divisibility sufficient conditions]
For $n=qk+r>k^2$, $0\le r<k$, the inequality $p(n,k)\le n/k$ holds whenever $q\nmid\binom{k-1}{r}$. In particular, it holds if $qk\nmid L_k$, or if none of the integers $n-j$, $2\le j\le k-2$, divides $L_k$. Indeed, every counterexample has $2\le r\le k-3$ by \autoref{thm:quotient}, and $n-r\mid L_k$ by \eqref{eq:farhi}. Thus $n\ge L_k+k-2$ is also sufficient. The general cutoff in \eqref{eq:explicitcutoff} is stronger, since the central binomial coefficient divides $D_k$ by \eqref{eq:farhi}.
\end{remark}

\section{Complementary-divisor congruences}\label{sec:complement}

The quotient-divisibility condition permits us to study the complementary divisor $h=\binom{k-1}{r}/q$ rather than $q$ itself. A lower bound on $h$ translates directly into an upper bound on $n$.

Throughout this section, write a counterexample as $n=qk+r>k^2$, with $0\le r<k$, and put
\begin{equation}\label{eq:comp-notation}
 \begin{gathered}
 P=k+1,\qquad B=\binom{k-1}{r},\qquad h=B/q,\\
 s=k-1-r,\qquad \rho=\min(r,s),\qquad
 \eta=\begin{cases}
 (-1)^\rho,&r\le s,\\
 -(-1)^\rho,&r>s.
 \end{cases}
 \end{gathered}
\end{equation}
By \autoref{thm:quotient}, $h$ is a positive integer and $\rho\ge2$. For every nonnegative integer $j$, define the effective modulus
\[
 A_j=\frac{P}{\gcd(P,L_{j+1})}.
\]
In the proofs below, congruences of rational numbers modulo a prime power are taken in the localization $\mathbb Z_{(\ell)}$; thus denominators coprime to $\ell$ are invertible.

\begin{proposition}[Complementary residues]\label{prop:composite}
Suppose $n=qk+r>k^2$ is a counterexample with $q>k$, and use the notation in \eqref{eq:comp-notation}. Then
\begin{equation}\label{eq:complement-residues}
 h\equiv(-1)^r\pmod{A_r},\qquad
 h\equiv(-1)^{s+1}\pmod{A_s}.
\end{equation}
These two congruences are equivalent to
\begin{equation}\label{eq:effective-modulus}
 h\equiv\eta\pmod{A_\rho}.
\end{equation}
In particular, when $k$ is even, $\eta=(-1)^r$.
\end{proposition}

\begin{proof}
Let $\ell^a\parallel P$ and put
$e=v_\ell(L_{r+1})=\lfloor\log_\ell(r+1)\rfloor$.
When $a>e$, the product representation
\[
 \frac{B}{r+1}=(-1)^r\prod_{i=2}^{r+1}
 \left(1-\frac{P}{i}\right)
 \equiv(-1)^r\pmod{\ell^{a-e}}
\]
follows because $v_\ell(i)\le e$ for every denominator in the product.
By \eqref{eq:qmod},
\[
 \frac{q}{r+1}\equiv1\pmod{\ell^{a-e}}.
\]
Since $B=qh$, this gives $h\equiv(-1)^r\pmod{\ell^{a-e}}$. Combining the prime-power congruences proves the first part of \eqref{eq:complement-residues}.

By symmetry, $B=\binom{k-1}{s}$, and \eqref{eq:qmod} gives $q\equiv-(s+1)\pmod P$. Applying the same argument with $s$ in place of $r$ therefore proves the second part of \eqref{eq:complement-residues}.

Let $R=\max(r,s)$. Since $L_{\rho+1}\mid L_{R+1}$, we have $A_R\mid A_\rho$. If $k$ is even, then $r+s=k-1$ is odd, so the signs in \eqref{eq:complement-residues} agree and equal $(-1)^r$. If $k$ is odd, the signs are opposite, but $A_R\mid2$. Indeed, $P$ is even and $R+1\ge P/2$. Every exact prime-power factor of $P$ that is a proper divisor of $P$ is at most $P/2$ and hence divides $L_{R+1}$. Thus $A_R=1$ unless $P$ is a power of $2$, in which case $A_R=2$, since $P/2\le R+1<P$. The two signs consequently agree modulo $A_R$ also in this case. In either parity, the congruence associated with the smaller residue implies the other one, and its sign is precisely $\eta$.
\end{proof}

\begin{corollary}[Bounds from the effective modulus]\label{thm:complement}
Suppose $n=qk+r>k^2$ is a counterexample with $q>k$,
and use the notation in \eqref{eq:comp-notation}.
If $A=A_\rho\ge2$, then either $(\eta,h)=(1,1)$ or
\begin{equation}\label{eq:effective-bound}
 n\le\frac{kB}{A+\eta}+r.
\end{equation}
\end{corollary}
\begin{proof}
By \eqref{eq:effective-modulus}, we have
$h\ge A+\eta$ unless $(\eta,h)=(1,1)$.
Substitute in $n=kB/h+r$.
\end{proof}

\begin{corollary}[Prime modulus $k+1$]\label{cor:complement}
Suppose $k+1$ is prime. For a counterexample $n=qk+r$ with $q>k$, using the notation in \eqref{eq:comp-notation}, one has
\[
 h\equiv(-1)^r\pmod{k+1}.
\]
If $r$ is odd then $n\le B+r$; if $r$ is even, either $h=1$ or $n\le kB/(k+2)+r$.
Consequently, the conjectured inequality holds for
\[
 n>\max\left\{k(k+1)-1,\binom{k-1}{\lfloor(k-1)/2\rfloor}+k-1\right\},
\]
except possibly at the explicit integers
\[
 n=k\binom{k-1}{2j}+2j,\qquad 1\le 2j<k.
\]
Outside these at most $\lfloor(k-1)/2\rfloor$ specified integers for each such $k$, every counterexample has $n=O(2^k/\sqrt{k})$ as $k\to\infty$.
\end{corollary}
\begin{proof}
Since $P$ is prime and $\rho+1<P$, the effective modulus $A_\rho$ equals $P$. Also $k$ is even, so $\eta=(-1)^r$. Apply \eqref{eq:effective-modulus} and \autoref{thm:complement}. The first threshold ensures $q>k$; the second excludes both cases other than $h=1$ with even $r$. The estimate follows from the central binomial coefficient bound and the fact that $k(k+1)=O(2^k/\sqrt{k})$.
\end{proof}

The known exception $(62,6)$ lies in the case $h=1$: here $q=10=\binom52$, $r=2$, and $k+1=7$. A second complementary-divisor condition follows by considering prime powers dividing $k+2$.

\begin{theorem}[Second complementary-divisor condition]\label{thm:secondcomp}
Let $n=qk+r>k^2$ be a counterexample, with the notation in \eqref{eq:comp-notation}. Suppose that $q>k$ or that $k+2$ is composite. For every prime power $\ell^a\parallel k+2$ with $a>e:=v_\ell(L_{\rho+2})$, at least one of the following divisibilities holds:
\begin{align*}
 \ell^{a-e}&\mid(\rho+1)\bigl(h-\eta(\rho+2)\bigr),\\
 \ell^{a-e}&\mid(\rho+2)\bigl(h-\eta(\rho+1)\bigr).
\end{align*}
Consequently,
\begin{equation}\label{eq:secondcomp}
 k+2\mid L_{\rho+2}(\rho+1)(\rho+2)
 \bigl(h-\eta(\rho+1)\bigr)
 \bigl(h-\eta(\rho+2)\bigr).
\end{equation}
In particular, if $k+2$ is prime and $q>k$, then
\begin{equation}\label{eq:kplus2prime}
 h\ge\rho+1,\qquad n\le\binom{k}{\rho+1}+r.
\end{equation}
\end{theorem}
\begin{proof}
Every prime divisor $\ell$ of $k+2$ is at most $q$ under the hypotheses. Indeed, if $k+2$ is composite, then $\ell\le(k+2)/2\le k\le q$. If $q>k$, the congruence \eqref{eq:qmod} excludes $q=k+1$, because $1\le r+1\le k$; hence $q\ge k+2$. Thus in both cases $\ell\nmid\binom nk$.

Let $\ell^a\parallel k+2$ and suppose $a>e$. Since $\ell^a>\rho+2$ and $\rho\ge2$, Kummer's theorem gives
\[
 [n]_{\ell^a}\ge[k]_{\ell^a}=\ell^a-2.
\]
Hence $n\equiv-1$ or $-2\pmod{\ell^a}$. Set $m=\ell^{a-e}$. The product formula for $B$ gives
\begin{align*}
 B=\binom{k-1}{\rho}
 &=(-1)^\rho\binom{\rho+2}{2}
       \prod_{j=3}^{\rho+2}\left(1-\frac{k+2}{j}\right)\\
 &\equiv(-1)^\rho\binom{\rho+2}{2}\pmod m,
\end{align*}
because $v_\ell(j)\le e$ for all the denominators in the product. As $qh=B$, for $u=1,2$ we have
\[
 h(n+u)=kB+h(r+u).
\]
If $r\le s$, then $r=\rho$ and $(-1)^\rho=\eta$. Reducing this identity modulo $m$ gives
\[
 h(n+u)\equiv-\eta(\rho+1)(\rho+2)+h(\rho+u)\pmod m.
\]
For $u=1$ and $u=2$, the right-hand side equals the first and the second expression in the statement, respectively. If $r>s$, then $r=k-1-\rho$, $(-1)^\rho=-\eta$, and $r\equiv-3-\rho\pmod m$. In this case the identity becomes
\[
 h(n+u)\equiv\eta(\rho+1)(\rho+2)-h(\rho+3-u)\pmod m.
\]
These are the negatives of the same two expressions, in reverse order. Since one of $n+1,n+2$ is divisible by $\ell^a$, one of the stated expressions is divisible by $m$. For prime powers with $a\le e$, the factor $L_{\rho+2}$ already contains $\ell^a$. Combining the prime-power conditions gives \eqref{eq:secondcomp}.

If $k+2$ is prime and $q>k$, then $k+2>\rho+2$, so \eqref{eq:secondcomp} implies
\[
 h\equiv\eta(\rho+1)\quad\text{or}\quad
 h\equiv\eta(\rho+2)\pmod{k+2}.
\]
For $\eta=1$, the least positive residue is at least $\rho+1$. For $\eta=-1$, it is at least $k-\rho\ge\rho+1$, since $2\rho\le k-1$. Thus in both cases $h\ge\rho+1$. Substitution in $n=kB/h+r$ and the identity
$k\binom{k-1}{\rho}/(\rho+1)=\binom{k}{\rho+1}$ prove \eqref{eq:kplus2prime}.
\end{proof}

The divisibility \eqref{eq:secondcomp} gives a finite bound on $k$ at fixed $\rho$ and $h$ whenever its right-hand side is nonzero and the theorem's hypotheses hold. As another consequence, if $k+2$ is prime, every counterexample satisfies
\[
 n\le\max\left\{k(k+1)-1,\binom{k}{\lfloor k/2\rfloor}+k-3\right\}
 =O(2^k/\sqrt{k}).
\]
Indeed, the first bound covers $q=k$, whereas \eqref{eq:kplus2prime} covers $q>k$. In contrast to \autoref{cor:complement}, this improved cutoff has no remaining complementary-divisor family.

\begin{corollary}[Finite reduction at fixed residue distance]\label{cor:h1}
Suppose $n=qk+r>k^2$ is a counterexample with $q=\binom{k-1}{r}$, where $0\le r<k$. Use $\rho$ and $\eta$ from \eqref{eq:comp-notation}. Then $q>k$ and
\begin{equation}\label{eq:rho-cutoff}
 \begin{gathered}
 k+2\mid T_{\rho,\eta},\\
 T_{\rho,1}=L_{\rho+2}\,\rho(\rho+2)(\rho+1)^2,\\
 T_{\rho,-1}=L_{\rho+2}\,(\rho+1)(\rho+2)^2(\rho+3).
 \end{gathered}
\end{equation}
In particular, for fixed $\rho$ there are only finitely many possible values of $k$, and every prime divisor of $k+2$ is at most $\rho+3$ (at most $\rho+2$ when $\eta=1$). Along any sequence of such counterexamples with $k\to\infty$,
\begin{equation}\label{eq:rholower}
 \rho\ge(1-o(1))\log k.
\end{equation}
The case $h=1$ is therefore impossible when $k+2$ is prime. If $k$ and $r$ are both even, then $\eta=1$ and the first cutoff applies. In that case, if $k+2=2\ell$ for an odd prime $\ell$, the only possible residue is $r=k/2$.
\end{corollary}
\begin{proof}
By \autoref{thm:quotient}, $\rho\ge2$ and $k\ge2\rho+1\ge5$. Hence
\[
 q=\binom{k-1}{\rho}\ge\binom{k-1}{2}>k,
\]
so \autoref{thm:secondcomp} applies without any further hypothesis. Substituting $h=1$ in \eqref{eq:secondcomp} gives the two cases in \eqref{eq:rho-cutoff}. Both $T_{\rho,1}$ and $T_{\rho,-1}$ are positive, and the asserted bounds on their prime divisors follow immediately from their factorizations. By the prime number theorem, $\log L_{\rho+2}\sim\rho+2$, and hence $\log T_{\rho,\eta}=(1+o(1))\rho$ as $\rho\to\infty$, uniformly in $\eta$. The inequality $k+2\le T_{\rho,\eta}$ therefore gives \eqref{eq:rholower} along any sequence with unbounded $k$. If $k+2$ is prime, \eqref{eq:kplus2prime} already excludes $h=1$.

Finally, if $k$ and $r$ are both even, then $\eta=(-1)^r=1$. If also $k+2=2\ell$, we have $\ell\le\rho+2$, so $\rho\ge\ell-2$. Since $r+(k-1-r)=2\ell-3$, it follows that $r$ is either $\ell-2$ or $\ell-1$. The evenness of $r$ gives $r=\ell-1=k/2$.
\end{proof}

\section{Exact verification and computation}\label{sec:computation}

The residual-factor method is classical in the work of Erd\H{o}s--Lacampagne--Selfridge \cite{ELS88,ELS93}. In their terminology the deficiency of a good coefficient is the number of $k$-smooth numerator terms. Any counterexample has positive deficiency: its numerator interval contains $qk=n-r$, and the residual of this term after stripping primes $\le k$ divides $q$; if nonunit, it supplies a prime divisor $\le q$ of the binomial coefficient. Thus the enumeration of positive-deficiency good coefficients in \cite[Tables~2--3]{ELS93} verifies the conjecture for $k\le101$. The online report \cite{J} extends this to $k\le200$. Direct enumeration of the candidate set $\mathcal C_k$ becomes infeasible well before $k=200$: already $\sum_r\tau\binom{k-1}{r}\approx5\cdot10^{11}$ at $k=200$, and the digit filter \eqref{eq:digit} reduces this only by a factor of about $4$. Below we describe a meet-in-the-middle search that avoids enumerating $\mathcal C_k$ and extends the verification to $k\le300$.

A candidate $n=qk+r$ can be verified without factoring $\binom nk$. First, for every prime $\ell\le k$, compute via Legendre's formula
\[
 E_\ell=v_\ell(n!)-v_\ell(k!)-v_\ell((n-k)!).
\]
If any $E_\ell>0$, then $p(n,k)\le k<n/k$ and the candidate is eliminated.

\begin{proposition}[Residual test]\label{prop:residual}
Suppose $n>k^2$ and $\binom nk$ has no prime factor
$\le k$. Put $q=\lfloor n/k\rfloor$, and let $b_j$
be the factor of $n-k+j$ remaining after removing
all prime-power factors with primes at most $k$.
Then
\[
 p(n,k)>\frac nk
 \quad\Longleftrightarrow\quad
 \begin{cases}
 b_j=1\text{ or }b_j\text{ is prime and }b_j>q\\
 \hfill\text{for each }1\le j\le k.
 \end{cases}
\]
\end{proposition}
\begin{proof}
Every prime $>k$ dividing a numerator term survives division by $k!$. If a residual $b_j>1$ has a prime factor $\ell\le q$, then $\ell$ divides $\binom nk$ and the conjectured inequality holds. If $b_j$ is composite with all its prime factors $>k$, its least prime divisor is at most $\sqrt{b_j}\le\sqrt n<n/k<q+1$, so that divisor is at most $q$. Conversely, when every nonunit residual is prime $>q$, all prime factors of the binomial coefficient exceed $q$ and hence $n/k$.
\end{proof}

The following is the finite sieve implemented for each
fixed $k$. Factor the integers $\binom{k-1}{r}$ by
factorial valuations, for $1\le r<k$, and enumerate
their divisors $q\ge k$. Apply
\eqref{eq:candidatefilters} and, whenever $q>k$,
\eqref{eq:qmod}.
Apply the digit filter \eqref{eq:digit}, discard
candidates for which $E_\ell>0$ for some prime
$\ell\le k$, and test the remaining candidates
using \autoref{prop:residual}.

For an alternative enumeration of $\mathcal S_k$, use $q\mid D_k$, which follows from \eqref{eq:farhi}. Enumerate the divisors $q>k$ of $D_k$ and recover $r=[q-1]_{k+1}$ using \eqref{eq:qmod}. Retain only $1\le r<k$ and check the stronger condition $q\mid\binom{k-1}{r}$. Handle $q=k$ separately by testing the residues $1\le r<k$. This avoids enumerating the divisors of every binomial coefficient separately, and gives the auxiliary finite bound $|\mathcal S_k|\le\tau(D_k)+k-1$.

The direct enumeration just described is practical only for small $k$. For larger $k$ we avoid listing the candidate set, using the following meet-in-the-middle search. Fix $k\ge61$ and $2\le r\le k-3$, and put $B=\binom{k-1}{r}$. For each prime $\ell<k$, let $a_\ell$ be the largest nonnegative integer $a\le v_\ell(B)$ such that
\[
 [r]_{\ell^j}\ge[k]_{\ell^j}\qquad(1\le j\le a+v_\ell(k)).
\]
By \autoref{thm:digit}, every quotient arising
from a counterexample has the form $q=\prod_\ell\ell^{e_\ell}$ with $0\le e_\ell\le a_\ell$. We call a prime $\ell$ \emph{auxiliary} if it belongs to one of two classes: primes $\ell<k$ with $a_\ell=0$ and $\ell\nmid k$, and primes $\ell$ with $k+1<\ell\le2k+50$. No auxiliary prime divides any candidate quotient.

For a counterexample with $q>3k$, every auxiliary prime $\ell$ satisfies $\ell<q<p(n,k)$, since $2k+50<3k$ for $k\ge61$. Kummer's theorem therefore gives the first-digit condition
\begin{equation}\label{eq:firstdigit}
 [qk+r]_\ell\ge[k]_\ell,
\end{equation}
which constrains only $[q]_\ell$. Together with \eqref{eq:qmod}, this confines $q$ modulo $M=(k+1)\ell_1\cdots\ell_j$ to an explicit set $\mathcal R$, where $\ell_1,\ldots,\ell_j$ are auxiliary primes chosen so that $\mathcal R$ is small. Split the primes with $a_\ell>0$ into two sets, placing every prime divisor of $k+1$ in the second set. Write $q=ab$ accordingly, so that every $a$ is invertible modulo $M$. Tabulate the residues $[b]_M$ in a hash table. For each $a$ and each $t\in\mathcal R$, look up the values of $b$ with $[b]_M=[ta^{-1}]_M$. Each matched pair is then tested for Kummer carries in $\binom nk$, $n=qk+r$, at every prime $p\le\min(q,5000)$, using all base-$p$ digits of $k$ for the smallest primes. If the two sets give rise to $N_1$ and $N_2$ partial products, respectively, and $H$ pairs are matched, the expected number of hash-table operations and retrieved matches is $O(N_2+N_1|\mathcal R|+H)$. 

The search is exhaustive because every counterexample satisfies all the imposed congruences, and every matched pair discarded by the final Kummer test has a prime divisor $p\le q$ of $\binom nk$. The condition \eqref{eq:firstdigit} is necessary only when $\ell\le q$, and the auxiliary primes are at most $2k+50<3k$, so the range $k\le q\le3k$ must be checked separately. There we test every $q\mid B$ directly, using Kummer's theorem at all primes $p\le q$. This test is exact, since $p(n,k)>n/k$ if and only if no prime $p\le\lfloor n/k\rfloor=q$ divides $\binom nk$.

\begin{theorem}[Computational verification]\label{thm:verified}
For $2\le k\le300$ and $n>k^2$, the inequality $p(n,k)\le n/k$ holds except at $(n,k)=(62,6)$.
\end{theorem}
\begin{proof}
For $2\le k\le60$, we carry out the finite enumeration described above. We apply the necessary conditions \cref{eq:qdivides,eq:candidatefilters,eq:qmod,eq:digit}, with \eqref{eq:qmod} imposed only when $q>k$. Candidates with $E_\ell>0$ for some prime $\ell\le k$ are discarded, and the remaining candidates are tested using \autoref{prop:residual}. The computation yields only the exception $(n,k)=(62,6)$. As a cross-check, we enumerate the candidate set $\mathcal S_k$ of \autoref{thm:count} by the alternative procedure using $D_k$ described above. For every candidate other than $(62,6)$, Legendre's formula identifies a prime divisor of $\binom nk$ not exceeding $\min(q,1000)$.

For $61\le k\le300$, every matched candidate with $q>3k$ has a prime divisor of $\binom nk$ not exceeding $\min(q,5000)$. The direct search over $k\le q\le3k$, which includes the strip $k^2<n<k(k+1)$ where $q=k$, examines $4\,039\,944$ candidates and finds no counterexample.
\end{proof}

\begin{remark}[Validation and cost]
We validated the meet-in-the-middle search against an independent implementation of the direct enumeration. First, we disabled the moduli $\ell_i$ and restricted the final test to the no-carry condition at $p\le7$ by requiring $[n]_{p^j}\ge[k]_{p^j}$ for all prime powers $p^j<4k$. Both programs then produce the same $4451$ triples $(k,r,q)$ for $20\le k\le75$, satisfying $q\mid\binom{k-1}{r}$, \eqref{eq:digit} and $q\equiv r+1\pmod{k+1}$. This count includes $9$ triples with $q<k$ and $7$ with $k\le q\le3k$. Of the $4435$ triples with $q>3k$, exactly $4057$ satisfy the full Kummer criterion at $p\le7$, in agreement with an independent count. Second, for $20\le k\le110$, every candidate removed by the moduli $\ell_i$ was confirmed to have a prime divisor $p\le q$ of $\binom nk$. The search also recovers $(62,6)$ and reproduces the case $k\le60$ above. A brute-force test of all $n<2\cdot10^5$ with $k\le15$, which uses none of the results of this paper, likewise finds only $(62,6)$. On a single core the search takes about $10$ seconds for $k\le200$ and about $80$ minutes for $k\le300$; the cost roughly doubles for every $8$--$10$ additional values of $k$.
\end{remark}

\subsection{Verification at fixed residue distance}
Unlike enumeration at fixed $k$, the finite reduction \eqref{eq:rho-cutoff} permits exhaustive verification of the complementary-divisor family at fixed $\rho$.

\begin{theorem}[Verification of the complementary-divisor family]
\label{thm:rhoverify}
Let $k\ge2$ and $0<r<k$ be integers, and put $\rho=\min(r,k-1-r)$. Suppose
\[
 n=k\binom{k-1}{r}+r>k^2,\qquad \rho\le70.
\]
Then $p(n,k)\le n/k$, except at $(n,k)=(62,6)$.
\end{theorem}

\begin{proof}
Put $q=\binom{k-1}{r}=\binom{k-1}{\rho}$. By \autoref{thm:quotient} and \autoref{cor:h1}, every counterexample satisfies $\rho\ge2$, $q>k$, and $k+2\mid T_{\rho,\eta}$, with $\eta$ as in \eqref{eq:comp-notation} and $T_{\rho,\eta}$ as in \eqref{eq:rho-cutoff}.

For each $2\le\rho\le70$ and $\eta\in\{1,-1\}$, enumerate the positive divisors $D$ of $T_{\rho,\eta}$, setting $k=D-2$. Retain only $k\ge2\rho+1$. If $\eta=(-1)^\rho$, set $r=\rho$; otherwise set $r=k-1-\rho$, retaining this second choice only when $k>2\rho+1$ so that $r>\rho$. In all, about $2\cdot10^9$ divisors are enumerated. Since $T_{\rho,\eta}<2^{127}$ for $\rho\le70$, every $k$ fits in $128$-bit integer arithmetic.

Put $n=qk+r$. For each prime $p<400$ with $p\le q$, test the first-digit condition $[n]_p\ge[k]_p$, which is necessary by Kummer's theorem. The residue $[q]_p$ is computed from the base-$p$ digits of $k-1$ and $\rho$ by Lucas's theorem. When $\rho\ge6$, we have $q\ge\binom{2\rho}{\rho}>400$, so every prime $p<400$ is admissible. 

The only candidate passing every test is $(n,k)=(62,6)$. Every other candidate has a prime divisor $p\le q$ of $\binom nk$, and hence satisfies $p(n,k)\le n/k$. 
\end{proof}

Combining \autoref{thm:verified} and \autoref{thm:rhoverify} gives an explicit lower bound for any further counterexample in the family.

\begin{corollary}\label{cor:h1bound}
Let $n=k\binom{k-1}{r}+r>k^2$ be a counterexample with $0<r<k$ and $(n,k)\ne(62,6)$, and put $\rho=\min(r,k-1-r)$. Then $k\ge301$, $\rho\ge71$, and
\[
 n\ge301\binom{300}{71}+71>3\cdot10^{72}.
\]
In particular, for $k\ge301$ with $k+1$ prime, the exceptional integers $n=k\binom{k-1}{2j}+2j$ of \autoref{cor:complement} need only be considered when $71\le2j\le k-72$.
\end{corollary}
\begin{proof}
By \autoref{thm:verified} and \autoref{thm:rhoverify}, we have $k\ge301$ and $r\ge\rho\ge71$. Hence
\[
 n=k\binom{k-1}{\rho}+r
 \ge301\binom{300}{71}+71.
\]
The last assertion follows from $\rho=\min(2j,k-1-2j)\ge71$.
\end{proof}

\section{Further directions}

\subsection{Extremal bounds in polynomial growth regimes}
A natural question suggested by the preceding discussion
is whether
\[
 F_A(k)=k^{o(1)}\qquad(k\to\infty)
\]
for every fixed $A>1$, or, equivalently, whether
\[
 \frac{\log G(k,k^\varepsilon)}{\log k}\to\infty
\]
for every fixed $\varepsilon>0$.
The equivalence follows from \eqref{eq:extremal-equivalence}
by varying $A$ and $\varepsilon$.
A sufficient (stronger) estimate would be $\log G(k,k^\varepsilon)\gg_\varepsilon(\log k)^2$ for every fixed $0<\varepsilon<1$. This suggests investigating whether the methods of \cite{K} extend to thresholds below $k$. Meaningful lower bounds for $F_A(k)$ would also help identify the correct scale.

\subsection{The pointwise conjecture}

A possible next step is to combine congruences modulo larger shifts $k+j$ with the divisibility chain and \eqref{eq:secondcomp}, seeking an upper bound on $\log n$ comparable to Konyagin's lower bound for $\log g(k)$.


\section*{Declaration of generative AI use}
The author used GPT-6.3 Astra (OpenAI)
to assist with the exploration of mathematical arguments,
literature searches, development of computational
verification procedures, and preparation and revision
of the manuscript.
The author used Claude Opus 5.5 (Anthropic) to check the
mathematical arguments, to write and validate the code
for the computations in \autoref{thm:verified} and
\autoref{thm:rhoverify}, and to revise the manuscript.
The author ran these computations independently.
The work builds on the author's earlier independent
research on binomial coefficients.
The author has reviewed and verified the mathematical
arguments and takes full responsibility for the accuracy,
originality, and integrity of the work.

\bibliographystyle{amsplain}
\bibliography{references}

\end{document}